\documentclass[11pt,a4paper]{article}

\usepackage[T1]{fontenc}
\usepackage[utf8]{inputenc}
\usepackage{times}
\usepackage{amsmath,amssymb,amsthm}
\usepackage[a4paper,margin=30mm]{geometry}
\usepackage{fancyhdr}
\usepackage[hidelinks]{hyperref}

\newtheorem{theorem}{Theorem}[section]
\newtheorem{corollary}[theorem]{Corollary}
\newtheorem{proposition}[theorem]{Proposition}
\newtheorem{lemma}[theorem]{Lemma}
\numberwithin{equation}{section}

\let\originalthanks\thanks
\renewcommand{\thanks}[1]{\originalthanks{\protect\raggedright#1}}

\hypersetup{
  pdftitle={Alon's conjecture on biclique partitions of random graphs},
  pdfauthor={Zijian Deng, Qinfei Tang, Caihong Yang},
  pdfsubject={Probabilistic combinatorics and graph decompositions},
  pdfkeywords={biclique partition number, random graph, edge decomposition}
}
\title{Alon's conjecture on biclique partitions of random graphs}
\author{
Zijian Deng\thanks{School of Mathematics and Statistics, Lingnan Normal University, Zhanjiang, China. Email: \texttt{zj1329205716@163.com}.}
\and
Qinfei Tang\thanks{Department of Mathematics Research, Fujian Institute of Education, Fuzhou, China. Email: \texttt{tqf9500@126.com} (corresponding author).}
\and
Caihong Yang\thanks{School of Mathematics and Physics, China University of Geosciences, Wuhan, China. Email: \texttt{yangch@cug.edu.cn}.}
}
\date{}

\begin{document}
\maketitle

\begin{abstract}
Let $\tau(G)$ denote the minimum number of complete bipartite subgraphs (bicliques) needed to partition the edge set $E(G)$. We prove that for every fixed $p\in(0,1)$, the difference $n-\tau(G(n,p))$ has order $\log n$ with high probability. These bounds hold uniformly on every compact subinterval of $(0,1)$. In particular, setting $p=1/2$ resolves Alon's conjecture that $n-\tau(G)$ has the same order of magnitude as the independence number of $G$. We also prove that a partition of $G(m,p)$ into at most $m$ nonstar bicliques exists with probability at most $\exp(-c_p m^2)$. Here each biclique has at least two vertices in each part.
\end{abstract}


\section{Introduction}

A \emph{biclique} in a graph $G$ consists of two disjoint nonempty sets $A,B\subseteq V(G)$ and all $|A||B|$ edges between them. Edges with both endpoints inside $A$ or inside $B$ may also be present in $G$. A biclique partition of $G$ is a collection of bicliques whose edge sets partition $E(G)$. We write $\tau(G)$ for the minimum size of such a partition and $\alpha(G)$ for the independence number of $G$.

Every graph $G$ on $n$ vertices satisfies
\begin{equation}\label{eq:stars}
  \tau(G)\le n-\alpha(G).
\end{equation}
Indeed, fix a maximum independent set $I$ and order the vertices outside $I$. In turn, take the remaining edges incident with each of these vertices as a single star, omitting empty stars. Every edge has an endpoint outside $I$, so this gives a partition.

Erd\H{o}s conjectured that equality holds in~\eqref{eq:stars} for almost every graph (see Kratzke, Reznick and West~\cite{krw}). Alon~\cite{alon} showed that for $G=G(n,1/2)$ the inequality is strict with high probability along a set of integers $n$ of density one. Alon, Bohman and Huang~\cite{abh} subsequently proved that $n-\tau(G)\ge (1+c)\alpha(G)$ with high probability for some constant $c>0$. Alon~\cite{alon} conjectured that $n-\tau(G)$ has order $\alpha(G)$. For $G=G(n,1/2)$, we have $\alpha(G)=(2+o(1))\log_2 n$ with high probability~\cite{be}. The conjecture is therefore equivalent to $\tau(G)\ge n-O(\log n)$ with high probability.

\begin{theorem}\label{thm:main}
For every $0<\eta<1/2$ there are constants $b_\eta,C_\eta>0$ such that, uniformly for $\eta\le p\le 1-\eta$, the graph $G=G(n,p)$ satisfies
\[
   b_\eta\log n\le \alpha(G)\le n-\tau(G)\le C_\eta\log n
\]
with high probability.
\end{theorem}

\begin{corollary}\label{cor:alon}
For $G=G(n,1/2)$, with high probability $\tau(G)=n-\Theta(\alpha(G))$.
\end{corollary}

For each fixed $0<p\le 1/2$ and $\varepsilon>0$, Chung and Peng~\cite{cp} established that $\tau(G(n,p))\ge n-O((\log n)^{3+\varepsilon})$ with high probability. For sufficiently small fixed $p$, Alon~\cite{alon} obtained a logarithmic bound of the correct order. Bohman and Hofstad~\cite{bh} determined the order of $n-\tau(G(n,p))$ throughout $0<p<1/2$. For fixed $p$ below a critical value $p_0\approx 0.312$, they proved that equality holds in~\eqref{eq:stars} with high probability. For $p_0<p<1/2$, they proved that $n-\tau(G)$ exceeds $\alpha(G)$ by a positive proportion with high probability. Their approach left open the logarithmic bound at $p=1/2$. Their counting estimate for bicliques with two large parts applies only when $p<1/2$. Theorem~\ref{thm:main} establishes the bound for $1/2\le p<1$ and gives uniform bounds on compact subintervals of $(0,1)$.

Here and below, $\log$ denotes the natural logarithm. Uniformity means that the supremum of the failure probability over the stated range of $p$ tends to zero as $n\to\infty$.

\section{Proof of Theorem~\ref{thm:main}}

A star is a biclique with a part of size one. Throughout this paper, a \emph{packing} refers to a collection of edge-disjoint bicliques. For a graph on $m$ vertices, let $D_m$ denote the property that its edges admit a partition into at most $m$ bicliques, none of them stars. The empty partition is allowed. We write $\Pr_p(D_m)$ for the probability that $G(m,p)$ has this property.

\begin{proposition}\label{prop:local}
For every $0<\eta<1/2$ there exist $c_\eta>0$ and $m_0=m_0(\eta)$ such that
\[
   \Pr_p(D_m)\le \exp(-c_\eta m^2)
\]
whenever $m\ge m_0$ and $\eta\le p\le 1-\eta$.
\end{proposition}

\begin{proof}[Deduction of Theorem~\ref{thm:main}]
We use the star-deletion argument of Chung and Peng~\cite{cp} and Alon~\cite{alon}. We begin with a minimum biclique partition of $G$. Whenever a star is present, we remove its centre. We then restrict all bicliques to the remaining vertices and discard those with no edges. At each step the surviving bicliques partition the induced subgraph, and at least one biclique disappears. Suppose that $m$ vertices and $r$ bicliques remain when this procedure stops. Then
\[
  r\le\tau(G)-(n-m),\qquad n-\tau(G)\le m-r\le m.
\]
Since $\tau(G)\le n$, we have $r\le m$. Thus the surviving vertices induce a graph with property $D_m$.

Take $C_\eta>2/c_\eta$ and put $k=\lceil C_\eta\log n\rceil$. For any fixed set of $m$ vertices, the induced graph has law $G(m,p)$. By Proposition~\ref{prop:local}, for $k\ge m_0$ the probability that some set of at least $k$ vertices induces a graph with this property is at most
\[
    \sum_{m=k}^n\binom nm e^{-c_\eta m^2}
    \le \sum_{m=k}^\infty e^{-c_\eta m^2/2}=o(1).
\]
It follows that $n-\tau(G)\le k-1<C_\eta\log n$ with high probability, uniformly in $p$.

The middle inequality in the theorem is~\eqref{eq:stars}. For the first, couple $G(n,p)$ and $G(n,1-\eta)$ so that the former is a subgraph of the latter. The clique number estimate of Bollob\'as and Erd\H{o}s~\cite{be}, applied to the complement of $G(n,1-\eta)$, gives
\[
  \alpha(G(n,1-\eta))=(2+o(1))\frac{\log n}{\log(1/\eta)}
\]
with high probability. Its independent sets remain independent in $G(n,p)$, so we may take $b_\eta=1/\log(1/\eta)$.
\end{proof}

\begin{lemma}\label{lem:bounded}
Fix $0<\eta<1/2$. There exists $\delta=\delta(\eta)>0$ with the following property for every fixed integer $L\ge2$. Consider packings of at most $m$ bicliques with smaller parts of sizes between $2$ and $L$. The probability that at least one such packing in $G(m,p)$ leaves at most $\delta m^2$ edges uncovered is bounded by $\exp(-c_{\eta,L}m^2)$. Here $c_{\eta,L}>0$, and the bound holds for all sufficiently large $m$, uniformly for $\eta\le p\le1-\eta$.
\end{lemma}

\begin{proof}
Write $[m]=\{1,\ldots,m\}$ and $N=\binom m2$. Fix a family $\mathcal A$
of at most $m$ subsets of $[m]$, each of size between $2$ and $L$. Following Bohman and Hofstad~\cite{bh}, associate to each $A\in\mathcal A$ and $v\notin A$ the set of edges
\[
  F(A,v)=\{uv\mid u\in A\},
  \qquad \mathcal F=\{F(A,v)\mid A\in\mathcal A,\ v\in[m]\setminus A\}.
\]
For a graph $H$ on $[m]$, let $M(H)$ be the maximum number of edges in a union of pairwise disjoint members of $\mathcal F$ contained in $E(H)$, and put $Y(H)=|E(H)|-M(H)$. A biclique with parts $A,B$, where $A\in\mathcal A$, is the disjoint union of the sets $F(A,v)$ for $v\in B$. Thus every packing with one part of each biclique in $\mathcal A$ leaves at least $Y(H)$ edges uncovered.

Take $H=G(m,p)$. For each possible edge $e$, put
\[
   g_e=\sum_{\substack{F\in\mathcal F\\ e\in F}} p^{|F|-1}.
\]
Conditioned on $e\in E(H)$, each set $F$ containing $e$ fails to lie in $E(H)$ with probability $1-p^{|F|-1}$. These failure events are decreasing with respect to the remaining independent edge indicators. By Harris's inequality~\cite{harris},
\begin{align}
  &\Pr\bigl(e\in E(H),\ F\nsubseteq E(H)
                \text{ for every } F\in\mathcal F \text{ containing } e\bigr)
                \notag\\
  &\hspace{18mm}\ge
     p\prod_{F\ni e}(1-p^{|F|-1})
     \ge p\exp\!\left(-\frac{g_e}{1-p}\right).
     \label{eq:harris}
\end{align}
The last inequality uses $|F|\ge2$ and $\log(1-x)\ge-x/(1-p)$ for $0\le x\le p$.

To sum~\eqref{eq:harris} over $e$, observe that for $q=1-\eta$ and every integer $a\ge2$ we have $a q^{a-1}\le 1+q+\cdots+q^{a-1}\le1/\eta$. Counting incidences between edges and members of $\mathcal F$ gives
\begin{equation}\label{eq:incidences}
  \sum_e g_e
  =\sum_{A\in\mathcal A}(m-|A|)|A|p^{|A|-1}
  \le m^2/\eta .
\end{equation}
Every edge satisfying the event in~\eqref{eq:harris} remains uncovered in every feasible collection. Jensen's inequality, \eqref{eq:incidences} and $N\ge m^2/4$ give
\begin{equation}\label{eq:mean}
  \mathbb E Y(H)
  \ge pN\exp\!\left(-\frac{\sum_e g_e}{(1-p)N}\right)
  \ge \beta N,\qquad \beta=\eta\exp(-4/\eta^2).
\end{equation}

Adding a single edge to $H$ cannot decrease the maximum number of covered edges $M(H)$. In a maximizing collection after the addition, at most one member uses the new edge. Dropping that member, if present, leaves a feasible collection in the original graph. At most $L$ covered edges are lost. Thus each edge indicator changes $Y(H)$ by at most $L$. Put $\delta=\beta/8$, so that $\delta m^2\le\beta N/2$. McDiarmid's inequality~\cite{mcdiarmid} gives
\begin{equation}\label{eq:concentration}
  \Pr\bigl(Y(H)\le\delta m^2\bigr)
  \le \exp\!\left(-\frac{\beta^2 N}{2L^2}\right).
\end{equation}

For any packing in the statement, choose a smaller part from each biclique, breaking ties arbitrarily. Its distinct chosen parts form a family $\mathcal A$ of the kind considered above. Listing those parts and padding the list with empty sets gives at most
\[
    \left(1+\sum_{a=2}^L\binom ma\right)^m
     =\exp\bigl(O_L(m\log m)\bigr)
\]
choices. A union bound in~\eqref{eq:concentration} proves the lemma.
\end{proof}

\begin{lemma}\label{lem:large}
Fix $0<\eta<1/2$ and $0<\delta<1$. There are an integer $L=L(\eta,\delta)$ and $c=c(\eta,\delta)>0$ with the following property. Consider packings of at most $m$ bicliques with both parts larger than $L$. The probability that some such packing in $G(m,p)$ covers at least $\delta m^2$ edges is at most $\exp(-cm^2)$. The bound holds for all sufficiently large $m$ and $0\le p\le1-\eta$.
\end{lemma}

\begin{proof}
We adapt Alon's union bound argument~\cite{alon}. Put $\lambda=\log(1/(1-\eta))$ and choose $L\ge2$ so that
\begin{equation}\label{eq:cutoff}
  2\log(2ea/\delta)\le\tfrac12\lambda a
  \qquad\text{for all integers }a>L.
\end{equation}
In a packing as in the statement, discard all bicliques with fewer than $\delta m/2$ edges. At least $\delta m^2/2$ edges remain, since there were at most $m$ bicliques. If $a\le b$ are the part sizes of a remaining biclique, then $a>L$ and $ab\ge\delta m/2$. In particular, $m/b\le 2a/\delta$. Since $x\log(em/x)$ is increasing on $(0,m]$, the number of ways to choose its parts is at most
\[
  \binom ma\binom mb
  \le \exp\bigl(2b\log(em/b)\bigr)
  \le \exp\bigl(2b\log(2ea/\delta)\bigr)
  \le \exp(\lambda ab/2).
\]

Fix a list $(a_i,b_i)_{i=1}^t$ of the remaining part sizes and put $S=\sum_{i=1}^t a_i b_i$. There are at most $\exp(\lambda S/2)$ ways to choose the parts. Restrict attention to choices with disjoint parts in each biclique and pairwise disjoint edge sets across bicliques. Each such choice requires exactly $S$ distinct edges, so the probability that they all occur is $p^S\le e^{-\lambda S}$. Since $S\ge\delta m^2/2$, the probability that this list occurs in a packing is at most $e^{-\lambda\delta m^2/4}$. There are at most $(m+1)m^{2m}$ lists of length at most $m$. Summing over them proves the claim.
\end{proof}

\begin{proof}[Proof of Proposition~\ref{prop:local}]
Take $\delta$ from Lemma~\ref{lem:bounded}, and then take $L$ from Lemma~\ref{lem:large} for this value of $\delta$. In a partition witnessing $D_m$, consider the bicliques whose smaller part has size at most $L$. If these bicliques leave at most $\delta m^2$ edges uncovered, the event in Lemma~\ref{lem:bounded} occurs. Otherwise, the remaining edges are covered by bicliques with both parts larger than $L$, so the event in Lemma~\ref{lem:large} occurs. The sum of the two probability bounds is at most $\exp(-c_\eta m^2)$ for some $c_\eta>0$ and all sufficiently large $m$.
\end{proof}



\section*{Acknowledgements}
This work was supported by the National Natural Science Foundation of China (No.~12161073), the GDUPT Talent Recruitment Project (No.~2024rcyj1007), and the Scientific Research Funds at China University of Geosciences (Wuhan) (Project No.~2026039).

\section*{Declaration on the use of AI}
OpenAI Codex was used in developing the proof and in drafting and revising the manuscript.

\end{document}